\documentclass[11pt,a4paper]{article}
\usepackage[T1]{fontenc}
\usepackage{lmodern,amsmath,amsthm,amssymb,microtype}
\usepackage[margin=26mm,top=25mm,bottom=25mm,footskip=12mm]{geometry}
\usepackage[hidelinks,pdftitle={Mader's conjecture on connectivity-keeping trees},
 pdfsubject={Vertex connectivity and tree embeddings},pdfkeywords={05C40, 05C05, Mader's conjecture, tree embedding}]{hyperref}
\newtheorem{theorem}{Theorem}[section]
\newtheorem{lemma}[theorem]{Lemma}
\newtheorem{remark}[theorem]{Remark}
\newtheorem{claim}{Claim}
\newtheorem*{es}{Erd\H{o}s--S\'os theorem}
\numberwithin{equation}{section}
\newcommand{\E}{\mathop{\mathbb E}\nolimits}
\newcommand{\ES}{Erd\H{o}s--S\'os}
\newcommand{\arxiv}[1]{\href{https://arxiv.org/abs/#1}{\mbox{arXiv:#1}}}
\newcommand{\doi}[2]{\href{https://doi.org/#1}{#2}}
\begin{document}

\title{Mader's conjecture on connectivity-keeping trees}

\author{Qinghai Liu\thanks{Center for Discrete Mathematics, Fuzhou University, Fuzhou, Fujian, 350108 China. Email: qliu@fzu.edu.cn.  Corresponding author.}~~~~~ Bo Ning\thanks{College of Computer Science, Nankai University, Tianjin 300350, China. Email: bo.ning@nankai.edu.cn.}
}
\date{}
\maketitle

\begin{abstract}
Let $k\ge 2$ and let $T$ be a tree of order $m$. In 2010, Mader
conjectured that every $k$-connected graph $G$ with
$\delta(G)\ge\lfloor 3k/2\rfloor+m-1$ contains a copy $T'$ of $T$
such that $G-V(T')$ is $k$-connected. We prove the conjecture and
show that the bound is best possible for each $T$. If $G$ is
triangle-free and $m\ge 2$, we show that $\delta(G)\ge k+m-1$
suffices. This bound is sharp for stars. The proof uses an extension
of the \ES\ theorem that allows us to change the images of some
vertices of a partially embedded tree.
\end{abstract}

\section{Introduction}

All graphs in this paper are finite and simple. We follow Bondy and
Murty~\cite{BM} for notation and terminology. In particular, $\mathrm{v}(G)$ and
$\mathrm{e}(G)$ denote the numbers of vertices and edges of $G$, respectively.
Copies of trees need not be induced.

Every graph of minimum degree at least $m-1$ contains every tree $T$
of order $m$. To see this, root $T$ at any vertex and embed its
vertices in order of nondecreasing distance from the root. When we
come to a vertex other than the root, at most $m-2$ neighbors of the
image of its parent have been used. For $m\ge 2$, a disjoint union
of copies of $K_{m-1}$ shows that the bound is best possible for
each $T$.

This example also has average degree $m-2$. Erd\H{o}s and S\'os
conjectured that every graph of average degree greater than $m-2$
contains every tree of order $m$ (see Erd\H{o}s~\cite[p.~30]{E}).
For stars, it suffices to consider a vertex of maximum degree.
For paths, the assertion follows from a theorem of Erd\H{o}s and
Gallai~\cite[Theorem~2.6]{EG}. For arbitrary trees, the greedy
argument shows that average degree greater than $2(m-2)$ suffices.
Indeed, if
$\mathrm{e}(G)>(m-2)\mathrm{v}(G)$, deleting a vertex of degree at
most $m-2$ preserves this inequality. Repeating this step leaves a
nonempty subgraph of minimum degree at least $m-1$.

The \ES\ conjecture attracted considerable attention for over six
decades. For some of the many partial results, see
\cite{ET,Fan,FH,FSun,GZ,STY,Sun,Tin,WLL,WH,Woz,YL,Zhou}.
Brandt and Dobson~\cite{BD} proved the conjecture for graphs of girth
at least five, and Sacl\'e and Wo\'zniak~\cite{SW} showed that it
suffices to exclude $C_4$. Hu and Chen~\cite{HC} proved it for graphs
of independence number two, and Yuan and Zhang~\cite{YZ4} settled
the case $\mathrm{v}(G)=m+4$. McLennan~\cite{Mc} proved the conjecture
for trees of diameter four. Yang and Zhang~\cite{YangZ} verified it
for trees of order nine. Fan, Hong and Liu~\cite[Corollary~1.2]{FHL}
established the conjecture for all spiders.

In the 1990s, Ajtai, Koml\'os, Simonovits and Szemer\'edi announced
a proof for all sufficiently large trees. F\"uredi and
Simonovits~\cite[Section~6.2]{FS} outlined their argument.

For dense graphs, Rozho\v{n}~\cite{R} and, independently, Besomi,
Pavez-Sign\'e and Stein~\cite{BPS} proved an approximate version.
For every $0<\varepsilon<1$ there is a $\gamma>0$ such that, for
all sufficiently large $n$ and all $m$ with $\varepsilon n\le m-1\le n$, every
$n$-vertex graph of average degree greater than $(1+\varepsilon)(m-1)$
contains every tree of order $m$ and maximum degree at most
$\gamma(m-1)$. Davoodi, Piguet, \v{R}ada and
Sanhueza-Matamala~\cite[Corollary~1.4]{DPRS} removed the restriction
on the maximum degree in this approximate result.

Besomi, Pavez-Sign\'e and Stein~\cite{BPS} proved the conjecture for
sufficiently large trees of bounded maximum degree when $n/m$ is
bounded. Pokrovskiy~\cite[Theorem~1.16]{P} removed the restriction
on $n/m$. Reed and Stein~\cite{ReStD,ReStE} proved the conjecture
for all trees of order $m\ge\varepsilon n$ whenever $\varepsilon>0$
is fixed and $n$ is sufficiently large.

In September 2026, Adamczewski and Bloom~\cite[Appendix~B.4, Theorem~4]{AB}
reported a proof of the full conjecture found by OpenAI's GPT-6 Astra
as part of the FrontierMath Erd\H{o}s project.

\begin{es}
Let $m\ge 2$. Every graph of average degree greater than $m-2$
contains a copy of every tree of order $m$.
\end{es}

In Section~\ref{section:embed}, we use a variant of the following counting argument.
Fix a root of $T$ and let $G$ be a graph of order $n$. Consider all
pairs $(\pi,j)$ such that $\pi=(v_1,\ldots,v_n)$ is an ordering of
$V(G)$ and $v_1v_j\in E(G)$. There are $2\mathrm{e}(G)(n-1)!$ such
pairs. For at most $(m-2)n!$ of them, $G[\{v_1,\ldots,v_j\}]$
contains no copy of $T$ rooted at $v_1$ (see Wood~\cite[Section~2]{W}).
If $2\mathrm{e}(G)>(m-2)n$, at least one pair therefore gives a copy of $T$.
Riordan and Scott~\cite[Theorem~2]{RS} simplified the proof and
determined the extremal graphs. If $T$ is not a star, the $T$-free
graphs of average degree $m-2$ are precisely the disjoint unions of
copies of $K_{m-1}$. If $T$ is a star, they are precisely the
$(m-2)$-regular graphs.

Yuan and Zhang~\cite{YZb} proposed a bipartite analogue of the \ES\
conjecture. A tree is \emph{balanced} if its two color classes
have the same size. Let $r\ge 3$ and let $G$ be a bipartite graph
with parts of sizes $p$ and $q$, where $p,q\ge 2r$. Yuan and Zhang
conjectured that if
$\mathrm{e}(G)>(r-1)(p+q-2r+2),$
then $G$ contains every balanced tree of order $2r$\footnote{The original conjecture need to be revised. To see this, let $r=5$ and $p=q=10$.
Let $G$ be a bipartite graph with bipartition
$(X_1\cup X_2,Y_1\cup Y_2)$, where
$|X_1|=|Y_1|=3$ and $|X_2|=|Y _2|=7.$
Join every vertex of $X_1$ to every vertex of $Y_2$ and every
vertex of $Y_1$ to every vertex of $X_2$. Finally, add a perfect
matching between $X_2$ and $Y_2$.}. They proved this for $r=3$.
The proposed bound is $2(r-1)^2$ less than the \ES\ bound and would
be sharp, as the disjoint union $K_{p-r+1,r-1}\cup K_{r-1,q-r+1}$ shows.
Motivated by a question of Yuan and Zhang, Caro, Patk\'os and
Tuza~\cite[Theorem~9\textup{(1)}]{CPT} proved that the same edge bound
forces a balanced double star of order $2r$ when $p,q\ge 4r^3$. It remains an interesting problem to formulate a complete
bipartite analogue of the \ES\ conjecture.

\subsection{Mader's conjecture}
Let $G$ be a $k$-connected graph, where $k\ge 2$, and let $T$ be a
tree of order $m$. We seek a copy $T'$ of $T$ in $G$ such that
$G-V(T')$ is still $k$-connected.

No lower bound on the average degree suffices, even for fixed $k$
and $m\ge 2$. Partition the vertex set of a clique of order $ks$
into $s$ sets of size $k$. For each part, add $m$ new vertices,
each with that part as its neighbourhood. Deleting fewer than $k$
vertices leaves the clique connected and each remaining new vertex
adjacent to a vertex of the clique. Thus the graph is $k$-connected,
and its average degree tends to infinity with $s$. Every connected
set of $m$ vertices meets some part of the clique. At least one of
the $m$ vertices added for that part survives the deletion of the
set and has degree at most $k-1$ in the remaining graph.

Chartrand, Kaugars and Lick~\cite{CKL} proved that if
$\delta(G)\ge\lfloor 3k/2\rfloor$, then $G-v$ is $k$-connected for
some $v\in V(G)$. As Mader~\cite{MO} observed, applying this result
$m$ times gives a set of $m$ vertices whose deletion leaves a
$k$-connected graph, provided that
\begin{equation}\label{threshold}
 \delta(G)\ge \left\lfloor\frac{3k}{2}\right\rfloor+m-1.
\end{equation}
Indeed, each deletion decreases the minimum degree by at most one.
This argument gives no information about the graph induced by the
deleted vertices.

Fujita and Kawarabayashi~\cite{FK} asked whether a minimum degree
condition depending only on $k$ and $m$ would allow these vertices
to be chosen so that they induce a connected graph. For $m=2$,
they showed that $\lfloor 3k/2\rfloor+2$ suffices. In 2010,
Mader~\cite{MP} proved that under \eqref{threshold} there is a path
$P$ of order $m$ such that $G-V(P)$ is $k$-connected. If $G$ is
$(k+1)$-connected, $P$ may even start at any prescribed vertex
(see Mader~\cite[p.~556, Theorem~2]{MO}).

For $k$-connected graphs, Mader~\cite{MP} conjectured that
\eqref{threshold} suffices to guarantee a copy $T'$ of any prescribed
tree $T$ of order $m$ such that $G-V(T')$ is $k$-connected
(see also~\cite[p.~557, Conjecture~1]{MO}).

For $k=1$, Diwan and Tholiya~\cite{DT} proved that every connected
graph of minimum degree at least $m$ contains a copy of $T$ whose
deletion leaves a nonempty connected graph. For $k=2$, Tian, Meng,
Lai and Xu~\cite{TMLX} proved the conjecture for stars and double
stars, and Lu and Zhang~\cite{LZ} proved it for trees of diameter
at most four. Hasunuma and Ono~\cite{HO} settled the case of trees
with at most five internal vertices, and Hong, Liu, Lu and
Ye~\cite{HLLY} proved the conjecture for caterpillars and spiders.
In 2022, Hong and Liu~\cite{HL} proved it for all trees when $k=2$
or $3$.

For arbitrary $k$, Mader~\cite{MT} proved that minimum degree at
least $2(k-1+m)^2+m-1$ suffices. Liu, Ying and Hong~\cite{LYH}
reduced this bound to $3k+4m-6$. Ma, Liu, Zhang and
Hong~\cite{MLZH} proved the conjecture for all trees obtained from a
path by adding a leaf at an arbitrary vertex.
Yang and Tian~\cite{YT} studied the analogous problem of preserving
$k$-edge-connectivity after deleting the vertices of a copy of $T$.

A related problem asks for a copy of $T$ whose edges can be deleted
while preserving $k$-connectivity. Clay and Jord\'an~\cite{CJ} proved
that $\delta(G)\ge k+m-1$ suffices. Liu and Ning~\cite{LN} extended
this result to forests. They proved that if $F$ is a forest with
$m$ vertices and $e$ edges, then every $k$-connected graph $G$ with
$\delta(G)\ge\max\{k+e,m-1\}$ contains a copy $F'$ of $F$ such that
$G-E(F')$ is $k$-connected. Both results also hold for
$k$-edge-connectivity.

Our first theorem settles Mader's conjecture\footnote{After attending the first author's talk in Changsha, P.R. China (Dec. 28, 2025), the second author built on the approach presented in the first author's slides and filled in several gaps in the earlier argument for $k=4$. Meanwhile, the first author developed a new approach that led to an independent proof of the same case. After discussing their respective proofs, the current authors decided to collaborate and explore the conjecture for general \(k\). Since the case $k=4$ has a special structural theorem, they decided to write the case still as an independent paper.}.

\begin{theorem}\label{main}
Let $k\ge 2$ and let $T$ be a tree of order $m\ge 1$.
Every $k$-connected graph $G$ with $\delta(G)\ge\lfloor 3k/2\rfloor+m-1$
contains a copy $T'$ of $T$ such that $G-V(T')$ is $k$-connected.
\end{theorem}

The bound is best possible for each $T$. In Section~\ref{section:sharp},
we give $k$-connected graphs of arbitrarily large order and minimum
degree $\lfloor 3k/2\rfloor+m-2$ in which the deletion of any connected set of $m$
vertices destroys $k$-connectivity.

\subsection{Triangle-free graphs}

Let $T$ be a tree of order $m\ge 2$ with bipartition $(A,B)$, where
$|A|\le |B|$. In the complete bipartite graph with both parts of size
$k+|B|-1$, deleting any copy of $T$ leaves just $k-1$ vertices in one
part. Luo, Tian and Wu~\cite{LTW} conjectured that every $k$-connected
bipartite graph $G$ with $\delta(G)\ge k+|B|$ contains a copy $T'$
of $T$ such that $G-V(T')$ is $k$-connected. Chu, Fujita, Park and
Ryu~\cite[Question~4.1]{CFPR} asked whether the same holds for
triangle-free graphs.

For triangle-free graphs, Fujita~\cite{F} proved that $k+1$ suffices
for edges when $k\ge 3$ and that $k+\lceil(m+1)/2\rceil$ suffices
for paths. Ma, Liu, Zhang and Hong~\cite{MLZHT} obtained the bound
$k+|B|$ for paths and for trees obtained by adding a leaf to a path.
For arbitrary trees, Chu, Fujita, Park and Ryu~\cite[Theorem~1.7]{CFPR}
proved that $2k+3m-4$ suffices. In their concluding remarks they
explained how to lower this bound to $2k+3m-5$ for nonstars and
noted that the same bound holds for stars. They asked in particular
whether $k+m-1$ suffices for stars.

Our second theorem gives the best possible bound in terms of $k$ and $m$ alone.

\begin{theorem}\label{triangle}
Let $k,m\ge 2$ and let $T$ be a tree of order $m$.
Every $k$-connected triangle-free graph $G$ with $\delta(G)\ge k+m-1$
contains a copy $T'$ of $T$ such that $G-V(T')$ is $k$-connected.
\end{theorem}

For a star, $|B|=m-1$, so the complete bipartite graph above shows
that the bound is sharp. For other trees, the difference between our
bound and the proposed bound $k+|B|$ is $|A|-1$.

\subsection{Outline of the proof}
Suppose that deleting the vertices of any copy of $T$ destroys
$k$-connectivity. Take one such copy and delete its vertices one at
a time, choosing a leaf whenever at least two vertices remain.
Let $y$ be the first vertex whose deletion destroys $k$-connectivity,
and let $D$ be the set of vertices deleted before $y$. Then $G-D$
has a $k$-vertex cut containing $y$. Let $U$ be the vertex set of a
component left by this cut. We choose a pair $(D,U)$ with
$|D|+|U|$ as small as possible, subject to the conditions in
Section~\ref{section:main}.

We look for another copy of $T$ in $G[D\cup U]$. This copy may use
only part of $D$, which is why we minimize $|D|+|U|$. We reserve a
set $Z\subseteq U$ to keep the vertices of the cut well-linked.
Put $X=U\setminus Z$. We show that repeating the deletion process with
a copy of $T$ in $G[D\cup X]$ would give a smaller pair.

The difficulty is that we have degree estimates in $G[D\cup X]$
only for vertices of $X$. Passing to $G[X]$ may cost each such
vertex as many as $m-1$ neighbors. Our extension of the \ES\
theorem allows us to keep some branches of $T$ in $D$ and move the
others into $X$. To obtain the degree estimates, we show that a
vertex of $X$ with too many neighbors in the union of $Z$ and the
cut can replace a vertex of $Z$ while keeping the cut well-linked.

\subsection{Organization of the paper}
In Section~\ref{section:main}, we deduce Theorems~\ref{main}
and~\ref{triangle} from a more general result, Theorem~\ref{protected},
and prove it using two lemmas. In Sections~\ref{section:embed}
and~\ref{section:exchange}, we give the proofs of the tree embedding
lemma and the exchange lemma for well-linked sets, respectively.
In Section~\ref{section:sharp}, we give a construction showing that
the minimum degree bound in Theorem~\ref{main} is best possible
for each tree.

\section{Proof of the main results}\label{section:main}

For $X\subseteq V(G)$, write $\mathrm{e}(X)=\mathrm{e}(G[X])$ and
let $N_G(X)$ be the set of vertices outside $X$ with a neighbor in
$X$. We call $X$ connected if $G[X]$ is connected. A graph is
$k$-connected if it has at least $k+1$ vertices and remains connected
after the deletion of any set of fewer than $k$ vertices.

We prove a common extension of Theorems~\ref{main} and~\ref{triangle}
in which the copy of $T$ must avoid a prescribed set $C$.

\begin{theorem}\label{protected}
Let $k\ge 2$, let $G$ be a $k$-connected graph and let $T$ be a tree
of order $m\ge 1$. Let $C\subseteq V(G)$ be such that either $C=\emptyset$,
$G[C]$ is $k$-connected or $G[C]$ is a complete graph of order $k$.
Suppose that $G-C$ contains a copy of $T$ and that one of the following conditions holds.
\begin{itemize}\setlength{\itemsep}{0pt}\setlength{\parskip}{0pt}
\item[\textup{(i)}] For every connected set $A\subseteq V(G)\setminus C$
with $1\le |A|\le\lfloor k/2\rfloor$ and every $k$-set
$Q\subseteq V(G)\setminus A$, some vertex of $A$ has at least $m$
neighbors outside $A\cup Q$.
\item[\textup{(ii)}] $G$ is triangle-free, $m\ge 2$ and
$d_G(v)\ge k+m-1$ for every $v\in V(G)\setminus C$.
\end{itemize}
Then $G-C$ contains a copy $T'$ of $T$ such that $G-V(T')$ is
$k$-connected.
\end{theorem}

To deduce Theorems~\ref{main} and~\ref{triangle}, take $C=\emptyset$.
In both cases $G$ contains a copy of $T$ by the greedy argument in
the introduction. Under the hypothesis of Theorem~\ref{main}, every
vertex of $A$ has at most $k+\lfloor k/2\rfloor-1$ neighbors in
$A\cup Q$, so \textup{(i)} holds. Theorem~\ref{triangle} follows
from \textup{(ii)}. We shall see in Section~\ref{section:sharp}
that condition~\textup{(i)} must be imposed on connected sets of
each order from $1$ to $\lfloor k/2\rfloor$.

We need two lemmas. The first reduces to the \ES\ theorem when
$W=\emptyset$ and $m\ge 2$. In our application, we order the vertices
of $T$ by successively deleting leaves. The set $W$ is an initial
segment of this ordering, and $D$ is its image.

\begin{lemma}\label{embed}
Let $T$ be a tree of order $m$ and let $W\subsetneq V(T)$ be such
that $T-W$ is connected. Let $\Gamma$ be a graph and let
$D\subsetneq V(\Gamma)$. Let $X=V(\Gamma)\setminus D$. Suppose that
$\psi$ is an embedding of $T[W]$ in $\Gamma[D]$ with image $D$. If
\begin{equation}\label{condition}
 \sum_{x\in X}d_{\Gamma}(x)>(m-2)|X|,
\end{equation}
then $T$ has an embedding $\varphi$ in $\Gamma$ such that
$\varphi(V(T)\setminus W)\subseteq X$ and, for each $w\in W$, either
$\varphi(w)=\psi(w)$ or $\varphi(w)\in X$.
\end{lemma}

In general, we cannot keep all the original images of the vertices
in $W$. Let $T$ be a star of order $m\ge 3$ and let $W$ consist of
its leaves. Join a stable set $D$ to a clique $X$, each of order
$m-1$, by a perfect matching and map $W$ bijectively onto $D$.
Each vertex of $X$ has degree $m-1$ but only one neighbor in $D$.
Thus, at most one leaf can retain its original image.

Our second lemma concerns the vertices that we reserve to maintain
connectivity. We say that $P\subseteq V(\Gamma)$ is \emph{well-linked}
in $\Gamma$ if, for every partition $(L,Q,R)$ of $V(\Gamma)$ with no edges
between $L$ and $R$,
\begin{equation}\label{wl}
 |Q\setminus P|\ge\min\{|L\cap P|,|R\cap P|\}.
\end{equation}
We allow empty parts and refer to $L$ and $R$ as the two sides
and to $Q$ as the separator.

\begin{lemma}\label{exchange}
Let $P$ be a set of $k\ge 2$ vertices of a graph $H$.
Let $Z\subseteq V(H)\setminus P$ be minimal under inclusion
such that $P$ is well-linked in $\Gamma=H[P\cup Z]$.
Suppose that $x\in V(H)\setminus V(\Gamma)$ has more than $k$
neighbors in $\Gamma$. Then there is a nonempty connected set
$A\subseteq Z$ with $|A|\le\lfloor k/2\rfloor$ and
$|N_{\Gamma}(A)|\le k$ such that, for each $z\in A$, $P$ is
well-linked in $H[(V(\Gamma)\setminus\{z\})\cup\{x\}]$.
\end{lemma}

The choice of $z$ matters in case~\textup{(i)} of Theorem~\ref{protected}.
We extend $N_{\Gamma}(A)$ to a $k$-set disjoint from $A$ and choose
$z$ to be the vertex of $A$ given by~\textup{(i)}.
We prove Lemmas~\ref{embed} and~\ref{exchange} in
Sections~\ref{section:embed} and~\ref{section:exchange}, respectively.

\begin{proof}[Proof of Theorem~\ref{protected}]
\renewcommand{\qedsymbol}{$\blacksquare$}
Suppose that no such copy exists. We have $\mathrm{v}(G)\ge k+m+1$.
Indeed, in \textup{(i)}, taking $A=\{v\}$ and $Q$ to be any $k$
neighbors of $v$ gives $d_G(v)\ge k+m$ for every $v\notin C$.
In \textup{(ii)}, the ends of any edge of a copy of $T$ in $G-C$
have disjoint neighborhoods, each of size at least $k+m-1$. Thus
$\mathrm{v}(G)\ge 2(k+m-1)\ge k+m+1$ in this case as well. In
particular, at least $k+1$ vertices remain after any $m$ deletions.

Order the vertices of $T$ as $t_1,\ldots,t_m$ so that, for each
$i<m$, $t_i$ is a leaf of $T[\{t_i,\ldots,t_m\}]$. For $m\ge 2$, we also require
$t_m$ to be a leaf of $T$. We can ensure this by reserving one leaf
for last and successively deleting other leaves.

For $D\subseteq V(G)\setminus C$ with $|D|<m$, let $W$ consist of
the first $|D|$ vertices in this ordering. We call $D$
\emph{admissible} if $G-D$ is $k$-connected and $D$ is the image
of an embedding of $T[W]$ in $G$. We allow $D=\emptyset$.
The embedding need not extend to a copy of $T$.

Take any copy of $T$ in $G-C$ and delete its vertices in the given
order. Let $y$ be the first vertex whose deletion destroys
$k$-connectivity and let $D$ consist of the vertices deleted before
$y$. Then $D$ is admissible and $G-D$ has a $k$-vertex cut $Q$
containing $y$. Indeed, adding $y$ to a vertex cut of size at most
$k-1$ in $G-D-y$ gives a vertex cut of $G-D$, necessarily of size $k$.

A \emph{fragment} of a $k$-connected graph $H$ is a nonempty set
$U\subseteq V(H)$ with $|N_H(U)|=k$ and $U\cup N_H(U)\ne V(H)$.
By $k$-connectivity, each component of $G-D-Q$ has neighborhood $Q$
in $G-D$. Since $y\notin C$, we have $|Q\cap C|<k$, so if $C\ne\emptyset$,
then $C\setminus Q$ is nonempty and connected. Hence some component
of $G-D-Q$ is disjoint from $C$. Its vertex set $U$ is a fragment of
$G-D$ with neighborhood $Q$.

Choose $(D,U)$ minimizing $|D|+|U|$ subject to $D$ being admissible
and $U$ being a fragment of $G-D$ disjoint from $C$. In \textup{(ii)}
with $m=2$, we require in addition that if $D=\{d\}$, then $d$ has a
neighbor in $N_{G-D}(U)$. The pair constructed above satisfies this
condition. Indeed, if $D=\{d\}$, then $dy$ is the chosen edge and $y\in Q$.

For the chosen pair, put
\[
 H=G-D,\qquad P=N_H(U),\qquad U'=V(H)\setminus(U\cup P).
\]
Thus $|P|=k$, $U'\ne\emptyset$ and no edge joins $U$ to $U'$.

\begin{claim}\label{size}
$H[U]$ is connected and $|U|>\lfloor k/2\rfloor$. Moreover, in
\textup{(ii)} we have $|D|+|U|\ge k+2m-2$.
\end{claim}

\begin{proof}[Proof of Claim~\ref{size}]
\renewcommand{\qedsymbol}{$\square$}
Each component of $H[U]$ has neighborhood $P$ in $H$ by
$k$-connectivity. Its vertex set could therefore replace $U$.
By minimality, $H[U]$ is connected.

In \textup{(i)}, if $|U|\le\lfloor k/2\rfloor$, taking $A=U$ and
$Q=P$ gives a vertex of $U$ with at least $m$ neighbors in $D$,
contrary to $|D|\le m-1$.

In \textup{(ii)}, suppose first that $U=\{u\}$. Since
$N_G(u)\subseteq D\cup P$ and $d_G(u)\ge k+m-1$, we have
$|D|=m-1$ and $N_G(u)=D\cup P$. If $m\ge 3$, then $G[D]$ contains
a copy of $T-t_m$ and hence an edge. If $m=2$, then there is an
edge between $D$ and $P$ by the additional condition. In either
case we obtain a triangle through $u$, a contradiction. Hence $H[U]$ contains an edge.
Its ends have disjoint neighborhoods in $G$, both contained in
$D\cup U\cup P$. Thus $|D|+|U|+k\ge 2(k+m-1)$, and
$|D|\le m-1$ gives $|U|\ge k+m-1$.
\end{proof}

When we repeat the deletion process, the set $D'$ of vertices
deleted before the first loss of $k$-connectivity need neither contain
$D$ nor be contained in $D$. We compare the resulting cut with $P$.

\begin{claim}\label{project}
Suppose that $G[D\cup U]$ contains a copy of $T$. Delete its vertices
from $G$ in the given order. Let $y$ be the first vertex whose
deletion destroys $k$-connectivity and let $D'$ consist of the vertices
deleted before $y$. Let $Q$ be a $k$-vertex cut of $G-D'$ containing $y$.
Partition $V(G-D')\setminus Q$ into nonempty sets $L$ and $R$ with
no edges between them. Then, for $F=(D\cup U)\setminus D'$, we have
\begin{equation}\label{estimate}
 1\le |Q\cap F|\le\min\{|P\cap L|,|P\cap R|\}.
\end{equation}
\end{claim}

\begin{proof}[Proof of Claim~\ref{project}]
\renewcommand{\qedsymbol}{$\square$}
As before, $D'$ is admissible and such a cut $Q$ exists. The lower
bound follows from $y\in Q\cap F$. By symmetry, it suffices to prove
$|Q\cap F|\le |P\cap R|$. Suppose otherwise. Then
\[
 B=(Q\setminus F)\cup(P\cap R)
 \quad\text{has size}\quad k-|Q\cap F|+|P\cap R|<k.
\]
Since $F,P,U'$ partition $V(G-D')$, we have $B\subseteq P\cup U'$.

We claim that $U'\cap R=\emptyset$. Indeed, every neighbour in $H$
of a vertex of $U'\cap R$ belongs to $P\cup U'$ and so is present
in $G-D'$. Since there are no edges between $L$ and $R$, we have
$N_H(U'\cap R)\subseteq (Q\setminus F)\cup(P\cap R)=B$.
Since $|B|<k$, $B\cap U=\emptyset$ and $H$ is $k$-connected,
the claim follows.

%We claim that $U'\cap R=\emptyset$. Indeed, every neighbor in $H$
%of a vertex of $U'\cap R$ belongs to $P\cup U'$ and so is present in
%$G-D'$. No such neighbor lies in $L$. Thus $N_H(U'\cap R)\subseteq B$.
%As $B$ misses $U$ and $H$ is $k$-connected, the claim follows.

We also have $R\cap C=\emptyset$. Otherwise, since $y\notin C$,
the set $C\setminus Q$ is connected and lies entirely in $R$.
As $C$ is disjoint from $F$ and $U'\cap R=\emptyset$, this gives
$C\subseteq B$, contrary to $|B|<k\le |C|$.
By $k$-connectivity, $N_{G-D'}(R)=Q$, so $R$ is a fragment of $G-D'$.
In case~\textup{(ii)} with $m=2$, if $D'=\{d'\}$, then $d'y$ is the
chosen edge, so $(D',R)$ satisfies the additional condition.
But $R\subseteq(F\setminus Q)\cup(P\cap R)$, whence
\[
 |D'|+|R|\le |D'|+|F|-|Q\cap F|+|P\cap R|<|D|+|U|,
\]
contrary to the choice of $(D,U)$.
\end{proof}

We first use Claim~\ref{project} to settle case~\textup{(ii)} when
$m=2$. We can choose an edge of $G[D\cup U]$ and order its ends so
that $D\subseteq D'$. If $D=\emptyset$, take any edge of $H[U]$.
If $D=\{d\}$, then $d$ has a neighbor $u\in U$. Otherwise, $N_G(U)=P$. Then $U$ is also a fragment of $G$, and
$(\emptyset,U)$ contradicts the choice of $(D,U)$. Map $t_1$ to $d$ and $t_2$ to $u$. Since $G-d$ is $k$-connected, we have
$D'=\{d\}$.
%If $D=\emptyset$, take any edge of $H[U]$. If $D=\{d\}$, then $d$ has a neighbor $u\in U$, for otherwise $U$ would be a fragment of $G$ and $(\emptyset,U)$ would contradict minimality. Map $t_1$ to $d$ and $t_2$ to $u$. Since $G-d$ is $k$-connected, we have $D'=\{d\}$.

With the notation of Claim~\ref{project}, we now have $F\subseteq U$
and, by Claim~\ref{size}, $|F|=|D|+|U|-|D'|\ge k+1$. Since $|Q|=k$,
we may assume that $A=F\cap L$ is nonempty. There are no edges
from $F$ to $U'$, so
\[
 N_{G-D'}(A)\subseteq (Q\cap F)\cup(P\setminus R).
\]
By \eqref{estimate}, the set on the right has at most $k$ vertices.
Since $U'$ is nonempty and disjoint from $A$ and the set on the
right, $k$-connectivity forces equality in both the inclusion and
the bound. Thus $A$ is a fragment of $G-D'$ with $y\in N_{G-D'}(A)$,
so $(D',A)$ satisfies the additional condition. As $y\in F\setminus A$, we have
$|D'|+|A|<|D'|+|F|=|D|+|U|$, a contradiction.

We may now assume that $m\ge 3$ in case~\textup{(ii)}. The additional
condition no longer applies, so the minimality of $|D|+|U|$ gives
\begin{equation}\label{end}
 |N_H(A)|\ge k+1\qquad\text{for every }\emptyset\ne A\subsetneq U.
\end{equation}
Indeed, $U'$ misses $A\cup N_H(A)$, so any set violating \eqref{end}
would be a smaller fragment of $H$.

We next show that for every $v\in U$, the set $P$ is well-linked
in $H[P\cup(U\setminus\{v\})]$. Otherwise, for some $v\in U$, there
is a partition $(L,Q,R)$ of the vertex set of this graph with no
edges between $L$ and $R$ such that
\[
 |Q\cap U|<\min\{|P\cap L|,|P\cap R|\}\le\lfloor k/2\rfloor.
\]
By Claim~\ref{size}, $|U\setminus\{v\}|\ge\lfloor k/2\rfloor$, so we may
assume that $L\cap U\ne\emptyset$. Since
$N_H(L\cap U)\subseteq\{v\}\cup(Q\cap U)\cup(P\setminus R)$, we have
$|N_H(L\cap U)|\le 1+|Q\cap U|+k-|P\cap R|\le k$, contrary to \eqref{end}.

Choose $Z\subseteq U$ of minimum size such that $P$ is well-linked
in $\Gamma=H[P\cup Z]$. Put $X=U\setminus Z$ and $Y=D\cup X$.
Subject to the choice of $|Z|$, maximize $\mathrm{e}(Y)$.
We call any such $Z$ \emph{optimal}. By the preceding
paragraph, $X\ne\emptyset$.

\begin{claim}\label{nocopy}
For every optimal $Z$, the graph $G[Y]$ contains no copy of $T$ and
\begin{equation}\label{ave}
 \sum_{x\in X}d_{G[Y]}(x)\le (m-2)|X|.
\end{equation}
\end{claim}

\begin{proof}[Proof of Claim~\ref{nocopy}]
\renewcommand{\qedsymbol}{$\square$}
Suppose that $G[Y]$ contains a copy of $T$ and apply
Claim~\ref{project} to this copy. Since $D'$ misses $P\cup Z$, we
may restrict $(L,Q,R)$ to $V(\Gamma)$. As $P$ is well-linked in $\Gamma$,
\eqref{wl} and \eqref{estimate} give
\[
 |Q\cap Z|\ge\min\{|P\cap L|,|P\cap R|\}\ge |Q\cap F|.
\]
This is impossible, since $Z\subseteq F$ and $y\in(Q\cap F)\setminus Z$.

Since $D$ is admissible, $T[W]$ has an embedding in $G$ with image $D$,
where $W=\{t_1,\ldots,t_{|D|}\}$. By the choice of the ordering,
$T-W$ is connected. If \eqref{ave} failed, Lemma~\ref{embed} applied
to $G[Y]$ would give a copy of $T$ in $G[Y]$.
\end{proof}

Fix $x\in X$. If $x$ has at most $k$ neighbors in $\Gamma$, then
$d_{G[Y]}(x)\ge m-1$, since $d_G(x)\ge k+m-1$ and $x$ has no
neighbors in $U'$. Suppose then that $x$ has more than $k$
neighbors in $\Gamma$. By Lemma~\ref{exchange}, there is a nonempty
connected set $A\subseteq Z$ with $|A|\le\lfloor k/2\rfloor$ and
$|N_{\Gamma}(A)|\le k$ such that replacing any vertex of $A$ by $x$
in $Z$ keeps $P$ well-linked.

In \textup{(i)}, extend $N_{\Gamma}(A)$ to a $k$-set $Q$ by adding vertices
of $P$. This is possible since $|P|=k$ and $P\cap A=\emptyset$.
Every neighbor of $A$ outside $A\cup Q$ lies in $Y$. Thus some
$z\in A$ has at least $m$ neighbors in $Y$.

In \textup{(ii)}, the same conclusion holds if $|A|\ge 2$. Indeed, if
every vertex of $A$ had at most $m-1$ neighbors in $Y$, each end
of an edge in $G[A]$ would have at least $k$ neighbors
in $A\cup N_{\Gamma}(A)$. These two sets of neighbors are disjoint, whereas
$|A\cup N_{\Gamma}(A)|\le\lfloor k/2\rfloor+k<2k$. If $A=\{z\}$, we still
have $|N_G(z)\cap Y|\ge m-1$ since $d_{\Gamma}(z)\le k$.

In either case, put $Z'=(Z\setminus\{z\})\cup\{x\}$,
$X'=U\setminus Z'$ and $Y'=D\cup X'=(Y\setminus\{x\})\cup\{z\}$.
Since $Z'$ has the same size as $Z$ and $P$ is well-linked in
$H[P\cup Z']$, we have $\mathrm{e}(Y)\ge\mathrm{e}(Y')$. Hence
\begin{equation}\label{swap}
 d_{G[Y]}(x)\ge |N_G(z)\cap(Y\setminus\{x\})|\ge |N_G(z)\cap Y|-1.
\end{equation}
In case~\textup{(i)}, every $x\in X$ therefore has degree at least
$m-1$ in $G[Y]$, contrary to \eqref{ave}. In case~\textup{(ii)},
the lower bound is $m-2$, so equality holds in \eqref{ave} and
\begin{equation}\label{equal}
 d_{G[Y]}(x)=m-2\qquad\text{for every optimal $Z$ and every $x\in X$.}
\end{equation}

Fix $x\in X$. By \eqref{equal} and $d_G(x)\ge k+m-1$, the vertex $x$
has more than $k$ neighbors in $\Gamma$. The set $A$ given by
Lemma~\ref{exchange} must consist of a single vertex $z$, since
otherwise \eqref{swap} would give $d_{G[Y]}(x)\ge m-1$. As
$|N_G(z)\cap Y|\ge m-1$, equality holds throughout \eqref{swap}.
Thus $xz\in E(G)$ and $\mathrm{e}(Y')=\mathrm{e}(Y)$, so $Z'$ is
also optimal.

If $x$ has a neighbour $w\in X$, then $wz\notin E(G)$ since $G$ is
triangle-free. Hence $d_{G[Y']}(w)=d_{G[Y]}(w)-1$, contrary to
\eqref{equal} since $w\in X\cap X'$. Thus $X$ is a stable set for
every optimal $Z$. In particular, both $X$ and $X'$ are stable.
Applying \eqref{equal} to $x\in X$ and $z\in X'$, we see that each
has $m-2$ neighbors in $D$. Since $xz\in E(G)$, these two sets of
neighbors are disjoint. Thus
\[
 2(m-2)\le |D|\le m-1.
\]
As $m\ge 3$, we have $m=3$ and $|D|=2$. But then the edge of
$G[D]$ corresponding to $T-t_m$, together with an edge from $x$
to $D$, gives a copy of $T$ in $G[Y]$, contrary to Claim~\ref{nocopy}.
\end{proof}

\begin{remark}
The same argument also yields the theorem of Diwan and
Tholiya~\cite{DT}. Let $G$ be connected with $\delta(G)\ge m$.
Since at least one vertex remains after deleting $m$ vertices,
we may choose $(D,U)$ as above with $C=\emptyset$ and $k=1$
under the contrary assumption. Since $|P|=1$, we have $\min\{|P\cap L|,|P\cap R|\}=0$. The proof of Claim~2
rules out any copy of $T$ in $G[D\cup U]$. However, every vertex
of $U$ has at least $m-1$ neighbours in $D\cup U$, so Lemma~2.2
gives a contradiction.
\end{remark}

%The same argument gives the theorem of Diwan and
%Tholiya~\cite{DT}. Let $G$ be connected with $\delta(G)\ge m$.
%Suppose that deleting any copy of $T$ disconnects $G$.
%At least one vertex remains after the deletions, so the first
%deletion that disconnects the graph still gives a cut vertex.
%We can therefore choose $(D,U)$ as above with $C=\emptyset$ and
%$k=1$. Since $|P|=1$, we have $\min\{|P\cap L|,|P\cap R|\}=0$.
%The proof of Claim~\ref{project} now rules out any copy of $T$ in
%$G[D\cup U]$. However, each vertex of $U$ has at least $m-1$ neighbors
%in $D\cup U$, so Lemma~\ref{embed} with $X=U$ gives such a copy.

\section{A tree embedding lemma}\label{section:embed}

In Lemma~\ref{embed}, root $T$ at a vertex of $T-W$. Since $T-W$
is connected, all descendants of a vertex in $W$ also belong to $W$.
Suppose we map $v$ to $x\in X$. For each child $w\in W$ of $v$ with
$x\psi(w)\in E(\Gamma)$, we may keep the original images of $w$ and
all its descendants. Thus the choice of $x$ determines which children
of $v$ we must embed in $X$.

Let $T$ be a tree rooted at $r$ and let $H$ be a graph with at least one vertex.
For each $x\in V(H)$, fix a set $M_x\subseteq V(T)\setminus\{r\}$.
A \emph{permitted embedding} of $T$ in $H$ is an embedding $\varphi$
of a subtree $S$ of $T$ in $H$ such that $r\in V(S)$ and, for every
$v\in V(S)$, each child of $v$ in $T$ that belongs to $M_{\varphi(v)}$
also belongs to $V(S)$. In particular, if $M_x=V(T)\setminus\{r\}$
for every $x$, then $S=T$.

\begin{lemma}\label{permitted}
If $\sum_{x\in V(H)}|M_x|<2\mathrm{e}(H)+\mathrm{v}(H)$, then $T$ has a permitted
embedding in $H$.
\end{lemma}

\begin{proof}
We adapt the proof of Riordan and Scott~\cite[Theorem~7]{RS}.
Let $\pi$ be a uniformly random ordering of $V(H)$ and let $x$ be
its first vertex. For each subtree $F$ of $T$, let $u$ be its vertex
nearest to $r$. In defining permitted embeddings of $F$, we root $F$
at $u$ and use the sets $M_v\cap(V(F)\setminus\{u\})$ for $v\in V(H)$.

Let $b_F(\pi)$ be the number of neighbors of $x$ in the shortest
initial segment of $\pi$ whose vertices induce a subgraph admitting
a permitted embedding of $F$ with $u$ mapped to $x$. If there is
no such segment, put $b_F(\pi)=d_H(x)+1$. We prove by induction on
$\mathrm{v}(F)$ that
\begin{equation}\label{jump}
 \E b_F(\pi)\le \E\bigl|M_x\cap (V(F)\setminus\{u\})\bigr|.
\end{equation}
The lemma follows by taking $F=T$. Indeed, if $T$ had no permitted
embedding, we would have $b_T(\pi)=d_H(x)+1$ for every $\pi$.
Multiplying \eqref{jump} by $\mathrm{v}(H)$ would then give
$2\mathrm{e}(H)+\mathrm{v}(H)\le\sum_{v\in V(H)}|M_v|$, a contradiction.

If $\mathrm{v}(F)=1$, both sides of \eqref{jump} are zero. Otherwise,
let $s$ be a child of $u$ in $F$, and let $A$ and $B$ be the components
of $F- us$ containing $s$ and $u$, respectively. We try to embed
$B$ in an initial segment of $\pi$ and, if necessary, $A$ in a
disjoint final segment.

Let $Y$ consist of those neighbors $y$ of $x$ for which the subgraph
induced by the final segment of $\pi$ starting at $y$ admits no
permitted embedding of $A$ mapping $s$ to $y$. We claim that
\begin{equation}\label{rotate}
 \E |Y|\le \E b_A(\pi).
\end{equation}
For each $y\in Y$, write $\pi=(x,P,y,Q)$, where $P$ and $Q$ are
possibly empty lists, and put $\sigma=(y,Q,x,P)$. The map
$(\pi,y)\mapsto(\sigma,x)$ is injective, since rotating $\sigma$ to
start at $x$ recovers $\pi$. The vertices preceding $x$ in $\sigma$
are precisely $y$ and the vertices of $Q$. By the choice of $y$,
they admit no permitted embedding of $A$ rooted at $y$. Thus, if
such an embedding exists, the shortest initial segment of $\sigma$
admitting one contains $x$. For fixed $\sigma$, this leaves at most
$b_A(\sigma)$ choices for the neighbour $x$ of $y$. If no such
embedding exists, the same bound holds since $b_A(\sigma)=d_H(y)+1$.
Summing over all orderings proves \eqref{rotate}.

If $B$ has a permitted embedding rooted at $x$, take the shortest
initial segment of $\pi$ admitting one and reverse the part of $\pi$
that follows it. Denote the resulting ordering by $\pi'$. If no such
embedding exists, put $\pi'=\pi$. This operation is an involution,
since it leaves the chosen segment and all its initial segments
unchanged.

We compare $b_F(\pi')$ with $b_B(\pi)$. If $B$ has no permitted
embedding rooted at $x$, then $b_F(\pi')\le d_H(x)+1=b_B(\pi)$.
If $s\notin M_x$, every permitted embedding of $B$ rooted at $x$
is already a permitted embedding of $F$, so again
$b_F(\pi')\le b_B(\pi)$.

Suppose now that the chosen segment exists and $s\in M_x$. We show
that $b_F(\pi')\le b_B(\pi)+|Y|+1$. If all neighbors of $x$ after
the segment belong to $Y$, the right-hand side is at least $d_H(x)+1$.
Otherwise, let $y$ be the last neighbour of $x$ in $\pi$ that follows
the segment and does not belong to $Y$. There is a permitted embedding
of $A$ rooted at $y$ in the final segment of $\pi$ starting at $y$.
In $\pi'$ all vertices of this final segment lie after the chosen
segment and no later than $y$. Joining the two disjoint embeddings
by $xy$ gives a permitted embedding of $F$ in the initial segment of
$\pi'$ ending at $y$. By the choice of $y$, all neighbors of $x$
strictly between the chosen segment and $y$ in $\pi'$ belong to $Y$.
This proves the bound.

Since $\pi'$ is also uniformly distributed, taking expectations
and using \eqref{rotate} gives
\[
 \E b_F(\pi)\le \E b_B(\pi)+\E b_A(\pi)+\Pr(s\in M_x).
\]
The sets $V(B)\setminus\{u\}$, $V(A)\setminus\{s\}$ and $\{s\}$
partition $V(F)\setminus\{u\}$. Applying the induction hypothesis
to $A$ and $B$ now gives \eqref{jump}.
\end{proof}

\begin{proof}[Proof of Lemma~\ref{embed}]
Root $T$ at $r\in V(T)\setminus W$. Apply Lemma~\ref{permitted} to
$H=\Gamma[X]$ with
\[
 M_x=(V(T)\setminus\{r\})\setminus\{w\in W:x\psi(w)\in E(\Gamma)\}
 \qquad (x\in X).
\]
Since $\psi$ maps $W$ bijectively onto $D$, exactly $|N_{\Gamma}(x)\cap D|$
vertices are excluded from $V(T)\setminus\{r\}$ in forming $M_x$.
Consequently $|M_x|=m-1-d_{\Gamma}(x)+d_H(x)$. By \eqref{condition},
\[
 \sum_{x\in X}|M_x|
   =(m-1)|X|+2\mathrm{e}(H)-\sum_{x\in X}d_{\Gamma}(x)<2\mathrm{e}(H)+|X|.
\]
Let $\varphi$ be a permitted embedding of $T$ in $H$, defined on
a subtree $S$ of $T$. Since $T-W$ is connected and every vertex of $T-W$
other than $r$ belongs to every $M_x$, it follows by induction on
the distance from $r$ that $T-W\subseteq S$.

Extend $\varphi$ to $V(T)$ by setting $\varphi(w)=\psi(w)$ for
each $w\in V(T)\setminus V(S)$. This map is injective since $D$ and
$X$ are disjoint. The edges of $T$ with both ends outside $S$ are
preserved by $\psi$. For an edge $vw$ with $v\in V(S)$ and
$w\notin V(S)$, the vertex $w$ is a child of $v$, since $S$ is
connected and contains $r$. Hence $w\notin M_{\varphi(v)}$ by the
definition of a permitted embedding. It follows that
$\varphi(v)\psi(w)\in E(\Gamma)$, as required.
\end{proof}

\section{An exchange lemma for well-linked sets}\label{section:exchange}

\begin{proof}[Proof of Lemma~\ref{exchange}]
Let $\Gamma=H[P\cup Z]$ and let $x\in V(H)\setminus V(\Gamma)$ have more than $k$
neighbors in $\Gamma$.
We consider only partitions $(L,Q,R)$ with no edges between $L$ and $R$.

Call such a partition of $V(\Gamma)$ \emph{tight} if equality holds
in \eqref{wl}. For $z\in Z$, let $\mathcal S(z)$ be the family of
tight partitions of $V(\Gamma)$ with $z\in Q$. By the minimality of
$Z$, some partition of $V(\Gamma-z)$ violates \eqref{wl}. Adding $z$
to the separator increases the left-hand side of \eqref{wl} by one
and leaves the right-hand side unchanged. Since $P$ is well-linked
in $\Gamma$, the resulting partition is tight. Thus
$\mathcal S(z)\ne\emptyset$.

In any tight partition, each vertex of $Q\cap Z$ has a neighbour
on each side. Indeed, if such a vertex has no neighbour in $L$,
moving it from $Q$ to $R$ violates \eqref{wl}. The same argument
applies with $L$ and $R$ interchanged.

For $z\in Z$, we may replace $z$ by $x$ in $Z$ while keeping $P$
well-linked if and only if $x$ has a neighbour on each side of
every partition in $\mathcal S(z)$.
Indeed, if $x$ has no neighbour in $L$ for some
$(L,Q,R)\in\mathcal S(z)$, then $(L,Q\setminus\{z\},R\cup\{x\})$ violates
\eqref{wl} after the exchange. Conversely, suppose that a partition
violates \eqref{wl} after the exchange. Its separator cannot contain
$x$, as replacing $x$ there by $z$ would give a violation in $\Gamma$.
We may assume that $x$ lies on the left side. Removing $x$ from that
side and adding $z$ to the separator gives a tight partition of $V(\Gamma)$
in $\mathcal S(z)$ whose right side contains no neighbour of $x$.

We next show that every union $Y$ of sides of tight partitions
satisfies
\begin{equation}\label{union}
 |N_{\Gamma}(Y)\cap Z|\le |Y\cap P|.
\end{equation}
For $S\subseteq V(\Gamma)$, put $f(S)=|N_{\Gamma}(S)\cap Z|$.
The function $f$ is submodular.
Indeed, $f(S)+|S\cap Z|$ counts the vertices of $Z$ in the union
of the closed neighborhoods of the vertices in $S$, and $|S\cap Z|$
is modular.

Suppose that we add to $Y$ a side $L$ of a tight partition $(L,Q,R)$.
As each vertex of $Q\cap Z$ has a neighbor in $L$, we have
$f(L)=|Q\cap Z|=\min\{|L\cap P|,|R\cap P|\}$. On the other hand,
in the partition with one side $Y\cap L$ and separator $N_{\Gamma}(Y\cap L)$,
the other side contains $R$. Thus $f(Y\cap L)\ge\min\{|Y\cap L\cap P|,|R\cap P|\}$
by \eqref{wl}. It follows that
\[
 f(Y\cup L)-f(Y)\le f(L)-f(Y\cap L)
 \le |(Y\cup L)\cap P|-|Y\cap P|.
\]
Starting with the empty set and adding the sides one at a time gives \eqref{union}.

Let $Y$ be the union of all sets $L$ disjoint from $N_H(x)$ that
occur as a side of a tight partition.
By \eqref{union},
\[
 |N_{\Gamma}(Y)\cap Z|+|N_H(x)\cap P|\le |Y\cap P|+|N_H(x)\cap P|\le k.
\]
Since $x$ has more than $k$ neighbors in $\Gamma$, it has a neighbor
$z\in Z\setminus N_{\Gamma}(Y)$. We may replace $z$ by $x$. Indeed,
if $x$ had no neighbor on one side of a partition in $\mathcal S(z)$,
that side would lie in $Y$ and contain a neighbor of $z$. As
$z\notin Y$, this would give $z\in N_{\Gamma}(Y)$, a contradiction.

Among the vertices of $Z$ that can be replaced by $x$, choose $z$
minimizing $|\mathcal S(z)|$. Let $A$ be the vertex set of the
component containing $z$ in the subgraph of $\Gamma$ induced by
$\{w\in Z:\mathcal S(w)=\mathcal S(z)\}$. By the criterion above,
$x$ can replace any vertex of $A$. For any
$(L,Q,R)\in\mathcal S(z)$, we have $A\subseteq Q\cap Z$, whence
$|A|\le\min\{|L\cap P|,|R\cap P|\}\le\lfloor k/2\rfloor$.
It remains to show that $|N_{\Gamma}(A)|\le k$.

For each $w\in N_{\Gamma}(A)\cap Z$, there is a partition in
$\mathcal S(w)\setminus\mathcal S(z)$. Indeed, if
$\mathcal S(w)\subseteq\mathcal S(z)$, then $x$ can replace $w$,
so the choice of $z$ forces $\mathcal S(w)=\mathcal S(z)$. Since
$w$ has a neighbor in $A$, this would give $w\in A$, a contradiction.
Fix such a partition for each $w$. Its separator misses $A$, since
all vertices in $A$ have the same family of tight partitions as $z$.
By connectedness, $A$ lies on one side. The opposite side is disjoint
from $A\cup N_{\Gamma}(A)$ and contains a neighbor of $w$.

Let $Y$ be the union of these opposite sides. Then
$N_{\Gamma}(A)\cap Z\subseteq N_{\Gamma}(Y)$ and $Y\cap N_{\Gamma}(A)=\emptyset$.
Applying \eqref{union} again gives
\[
 |N_{\Gamma}(A)|\le |N_{\Gamma}(Y)\cap Z|+|N_{\Gamma}(A)\cap P|
 \le |Y\cap P|+|N_{\Gamma}(A)\cap P|\le k. \qedhere
\]
\end{proof}

\section{Sharpness}\label{section:sharp}

The following construction shows that Theorem~\ref{main} is sharp
for each tree and that no order can be omitted from
condition~\textup{(i)} of Theorem~\ref{protected}. For related
examples, see Fujita and Kawarabayashi~\cite{FK}.

Let $k\ge 2$ and $m\ge 1$. Fix integers $t$ and $s$ with
$1\le t\le\lfloor k/2\rfloor$ and $s\ge 2$. Start with disjoint
sets $W_1,\ldots,W_s$ of $k$ vertices each. For $1\le i<s$, take a
new set $D_i$ of $m-1$ vertices and make $W_i\cup D_i\cup W_{i+1}$
a clique. For each $i\in\{1,s\}$, partition $W_i$ into sets $H_i$
and $L_i$ of sizes $k-t$ and $t$, respectively. Add a clique on
$Y_i\cup B_i$, where
\[
 |Y_i|=k+m-1-t,\qquad |B_i|=t.
\]
Join every vertex of $Y_i$ to every vertex of $H_i$ and every vertex
of $B_i$ to every vertex of $L_i$. All new sets are pairwise disjoint
and there are no further edges. Denote the resulting graph by $G$.

The graph $G$ is $k$-connected. Indeed, fewer than $k$ deletions
leave a vertex of each $W_i$, so the remaining vertices of the
cliques $W_i\cup D_i\cup W_{i+1}$ induce a connected graph. At each
end there is a matching of size $k$ from $Y_i\cup B_i$ to $W_i$.
At least one edge of this matching survives, attaching the remaining
vertices of the end clique to the connected graph.

The sets $W_j$ for $1\le j\le s$ and $H_i\cup B_i$ for $i\in\{1,s\}$
are all $k$-vertex cuts separating $Y_1$ from $Y_s$. Let $S$ be any
connected set of $m$ vertices. Suppose first that $S$ meets one of
these cuts, say $Q$. Both $Y_1\setminus S$ and $Y_s\setminus S$ are
nonempty, since $Y_1$ and $Y_s$ each have at least $m$ vertices and
are disjoint from $Q$. In $G-S$, the set $Q\setminus S$ separates
these two sets and has fewer than $k$ vertices.
If $S$ avoids all these cuts, then $S$ lies in $Y_1$ or $Y_s$, since
each $D_i$ has only $m-1$ vertices. Say $S\subseteq Y_i$. Then
\[
 N_{G-S}(B_i)=(Y_i\setminus S)\cup L_i,\qquad
 |N_{G-S}(B_i)|=(k-1-t)+t=k-1.
\]
This neighborhood separates $B_i$ from the opposite end. Thus in
either case $G-S$ is not $k$-connected.

The vertices in $B_i$ and $Y_i$ have degrees $k+m-2+t$ and
$2k+m-2-t$, respectively. All other vertices have degree at least
$2k+m-2$. Since $t\le\lfloor k/2\rfloor$, we have $\delta(G)=k+m-2+t$.
Taking $t=\lfloor k/2\rfloor$ gives $\delta(G)=\lfloor 3k/2\rfloor+m-2$.
Each $G[Y_i]$ contains every tree of order $m$, yet deleting the vertices
of any copy of such a tree in $G$ destroys $k$-connectivity.

Finally, take $C=\emptyset$ in Theorem~\ref{protected} and consider
the construction for arbitrary $t$. Let $A$ be a nonempty connected
set of at most $\lfloor k/2\rfloor$ vertices, and let $Q$ be a $k$-set
disjoint from $A$. If $|A|<t$, every vertex of $A$ has at least
$\delta(G)-k-(|A|-1)\ge m$ neighbors outside $A\cup Q$.

If $t<|A|\le\lfloor k/2\rfloor$, then $A$ contains a vertex outside
$B_1\cup B_s$, since $A$ is connected, no edge joins $B_1$ to $B_s$
and both sets have size $t$. Such a vertex has degree at least
$2k+m-2-t\ge k+\lfloor k/2\rfloor+m-1$, as $t<\lfloor k/2\rfloor$.
Again this gives at least $m$ neighbors outside $A\cup Q$.

For $A=B_i$, however, take any $k$-set $Q\subseteq Y_i\cup L_i$.
Every vertex of $A$ has exactly $|Y_i|+|L_i|-k=m-1$ neighbors
outside $A\cup Q$. Thus condition~\textup{(i)} fails for a set of
order $t$ and holds for all the other required orders.

\section*{Declaration on the use of generative AI}

\noindent AI tools were used to assist in discussing proof strategies, checking proofs, and polishing the exposition of this paper. The authors have carefully reviewed all outputs from these tools and take full responsibility for the mathematical content of the manuscript.

\section*{Acknowledgment}
The second author is grateful to Yingzhi Tian, who first introduced him to this problem and sparked his interest in it.

\begingroup
\small
\phantomsection

\endgroup
\end{document}